\documentclass[11pt,a4paper]{article}
\usepackage[T1]{fontenc}
\usepackage{lmodern}
\usepackage[margin=1in]{geometry}
\usepackage{amsmath,amssymb,amsthm}
\usepackage{microtype}
\usepackage{enumitem}
\usepackage{cite}
\usepackage[hidelinks]{hyperref}
\hypersetup{pdftitle={Variance Reduction Note 10: Importance Sampling for SVRG},pdfauthor={Kamran Fareed and Alina Lodhi}}
\newtheorem{assumption}{Assumption}
\newtheorem{lemma}{Lemma}
\newtheorem{theorem}{Theorem}
\newcommand{\E}{\mathbb{E}}
\newcommand{\R}{\mathbb{R}}
\newcommand{\norm}[1]{\left\|#1\right\|}
\newcommand{\ip}[2]{\left\langle #1,#2\right\rangle}

\setlist[itemize]{leftmargin=1.4em,itemsep=2pt,topsep=4pt,parsep=0pt}
\title{Variance Reduction Note 10: Importance Sampling for SVRG}
\author{Kamran Fareed \qquad Alina Lodhi\\
University of Agriculture Faisalabad\\
{\small kamrafareed96@gmail.com \qquad xieyunqi27@gmail.com}}
\date{}

\begin{document}
\maketitle
\vspace{-2em}
\begin{abstract}
How often should stochastic variance-reduced gradient (SVRG) sample a
component whose gradient can change ten times as fast as another's?
Sampling probabilities affect both the
size of a gradient correction and the weight needed to preserve its
mean. We derive the exact variance for any positive sampling law and
identify the law that minimizes it at a given iterate and snapshot.
A second choice, based on component smoothness bounds, gives a
uniform convergence guarantee without computing all the current
corrections. For a strongly convex finite sum, its epoch complexity
depends on the average component smoothness. Quadratic examples show
when the two sampling rules agree, how a poor choice can increase
variance, and why the direction of a step can matter even when the
components have identical smoothness constants.
\end{abstract}

\section{Changing the law of a gradient correction}
In a finite sum, the weight of a component in the objective and the
frequency with which an algorithm visits it are separate choices.
Throughout this note the objective has equal weights,
\begin{equation}\label{eq:sum}
 F(x)=\frac1n\sum_{i=1}^n f_i(x),\qquad x\in\R^d .
\end{equation}
Classical SVRG \cite{svrg2013} computes a full gradient at a reference
point $w$ and estimates how much it changes in moving from $w$ to $x$.
Note~4 sampled each component with probability $1/n$. Note~5
randomized the time at which the reference point changes, and Note~7
examined what happens when the estimated gradient is followed by a
proximal step. Here the epoch length is fixed and all updates are
ordinary gradient steps. The choice to be made is the distribution of
the index \emph{within} each epoch. Xiao and Zhang \cite{proxsvrg2014}
analyzed positive sampling probabilities for proximal SVRG. We study
the smooth case and use an epoch output specified in Section~3.

Fix two points $x,w$ and abbreviate
$d_i=\nabla f_i(x)-\nabla f_i(w)$ and
$\bar d=n^{-1}\sum_i d_i$. Choose $q=(q_1,\ldots,q_n)$ with
$q_i>0$ and $\sum_i q_i=1$. On drawing $I$ with
$\Pr(I=i)=q_i$, use
\begin{equation}\label{eq:estimator}
 v=\nabla F(w)+\frac{d_I}{nq_I}.
\end{equation}
Under this law, component $i$ contributes $q_i d_i/(nq_i)=d_i/n$
to the expected correction. Hence $\E_q v=\nabla F(x)$. Omitting
the reciprocal factor gives the conditional bias
$\sum_i(q_i-1/n)d_i$. The full gradient at $w$ already uses the
weights in \eqref{eq:sum}. Using the same
sampled index in both evaluations ensures that at $x=w$ the
correction vanishes for every draw.

\begin{lemma}[Variance at a fixed pair of points]\label{lem:local}
Define $V(q;x,w)=\E_q\norm{v-\nabla F(x)}^2$. Then
\begin{equation}\label{eq:variance}
  V(q;x,w)=\frac{1}{n^2}\sum_{i=1}^n\frac{\norm{d_i}^2}{q_i}
                  -\norm{\bar d}^2 .
\end{equation}
If $D=\sum_i\norm{d_i}>0$, set $\pi_i=\norm{d_i}/D$. For every
positive law $q$,
\begin{equation}\label{eq:mismatch}
 V(q;x,w)=
 \left(\frac{D^2}{n^2}-\norm{\bar d}^2\right)
 +\frac{D^2}{n^2}\sum_{i=1}^n\frac{(\pi_i-q_i)^2}{q_i}.
\end{equation}
\end{lemma}
\begin{proof}
Subtract $\nabla F(x)$ in \eqref{eq:estimator}. The result
$d_I/(nq_I)-\bar d$ is centered, so its squared norm has mean
$\E_q\norm{d_I/(nq_I)}^2-\norm{\bar d}^2$. This proves
\eqref{eq:variance}. Substituting $\norm{d_i}=D\pi_i$ and expanding
$\sum_i(\pi_i-q_i)^2/q_i=\sum_i\pi_i^2/q_i-1$ proves
\eqref{eq:mismatch}.
\end{proof}
When every correction is nonzero, $q=\pi$ is the unique
variance-minimizing law at these points. If some corrections vanish,
the same expression gives the infimum among positive laws. It can
be approached by mixing $\pi$ with an arbitrarily small uniform
probability. If $D=0$, every law gives zero variance. The first term
of \eqref{eq:mismatch} reflects the directions of the vectors. It
vanishes when all nonzero corrections point along a common ray, by
equality in the triangle inequality. The second term quantifies what
is lost by giving a large correction a small probability. For such
an index, the denominator $q_i$ magnifies even a single mismatch.

The fixed-pair optimum is a useful comparison for a sampling rule.
Implementing it literally generally requires all $n$ gradient
differences at the current iterate. Once those have been evaluated,
their average already gives the exact gradient change. A
distribution computed from fixed component information can be reused
over many iterations.

\section{Choosing probabilities from smoothness bounds}
\begin{assumption}\label{ass:geometry}
Each $f_i:\R^d\to\R$ is differentiable and convex with an
$L_i$-Lipschitz gradient, where the supplied bounds $L_i>0$ may
differ. Their average $F$ is $\mu$-strongly convex with $\mu>0$.
Write $x_\star$ for its unique minimizer, $h(x)=F(x)-F(x_\star)$,
$\bar L=n^{-1}\sum_i L_i$, and $L_{\max}=\max_i L_i$.
Norms are Euclidean.
\end{assumption}
There is a direct interpretation of the factor $1/(nq_i)$. Under
sampling law $q$, the functions $f_i/(nq_i)$ have expected value
$F$. Their gradient corrections are exactly the scaled differences
in \eqref{eq:estimator}. The $i$th rescaled function has smoothness
bound $L_i/(nq_i)$. Denote the largest bound by $L_q$ and the
curvature-proportional sampling law by $q^L$,
\begin{equation}\label{eq:lq}
 L_q=\max_i\frac{L_i}{nq_i},\qquad
 q_i^{L}=\frac{L_i}{\sum_j L_j}.
\end{equation}
Taking the $q$-weighted average of the ratios gives
$\sum_i q_i L_i/(nq_i)=\bar L$. Thus $L_q\geq\bar L$.
Equality requires all the ratios to be equal, since $q_i>0$.
This proves that $q^L$ uniquely minimizes their maximum. The
uniform law gives $L_q=L_{\max}$. The objective also has a
$\bar L$-Lipschitz gradient, so $\mu\leq\bar L\leq L_q$. These
comparisons concern the given bounds. A loose upper bound on one
component can make that component appear more important than its
observed corrections suggest.

\subsection*{A distribution that cancels all sampling noise}
On the line let $f_i(u)=a_i u^2/2+b_i u$ with $a_i>0$ and arbitrary
linear coefficients $b_i$. At points $x,w$ the corrections are
$a_i(x-w)$. For $x\ne w$ they point in the same direction, and their
relative magnitudes do not depend on either point. Taking $L_i=a_i$
therefore gives $q^L=\pi$ for every such pair and
\[
 \frac{d_I}{nq_I^L}=\bar a(x-w),\qquad
 \bar a=\frac1n\sum_i a_i .
\]
Each draw supplies the exact gradient correction. This can happen
even when the individual gradients at the minimizer are large
because the offsets cancel in the difference.

For numbers, take $n=3$ and $(a_1,a_2,a_3)=(1,1,10)$, so
$\bar a=4$. Formula~\eqref{eq:variance} gives the following values
for any $x\ne w$.
\[
 \begin{array}{lcc}
 q & L_q & V(q;x,w)/(x-w)^2\\ \hline
 (1/3,1/3,1/3)       &10&18\\
 (1/12,1/12,5/6)     & 4&0\\
 (5/12,5/12,1/6)     &20&256/5
 \end{array}
\]
In the last row, drawing the component of curvature ten gives a
correction of $20(x-w)$ after weighting. The mean is still $4(x-w)$.
In the middle row the steep component is common, but its inverse
weight is small. If the inverse weights were dropped in that row,
the mean correction would instead be $(17/2)(x-w)$. Changing
frequencies improves the estimator only in conjunction with the
appropriate correction.

\subsection*{A distribution that depends on the direction of motion}
Consider two quadratic functions on $\R^2$ with Hessians
$H_1=\operatorname{diag}(9,1)$ and $H_2=\operatorname{diag}(1,9)$.
Both have $L_i=9$, hence $q^L=(1/2,1/2)$. For a displacement
$x-w=(1,0)^\top$, the corrections are $(9,0)^\top$ and
$(1,0)^\top$. The fixed-pair optimum is $(9/10,1/10)$ and has zero
variance. For displacement $(0,1)^\top$ the optimal probabilities
are reversed. For displacement $(1,1)^\top$, the corrections have
equal length but point in different directions. Uniform sampling
is then optimal at the pair and its variance is $32$, as either
correction differs from the mean $(5,5)^\top$ by a vector of squared
norm $32$. A fixed law can therefore optimize the worst scaled
smoothness bound throughout a run while failing to minimize the
variance of some individual updates.

\paragraph{Available information and support.}
The deterministic scores in \eqref{eq:lq} can often be obtained from
the input data. For example, with $f_i(x)=\ell_i(a_i^\top x)$ and
$\ell_i'$ being $\beta_i$-Lipschitz, the chain rule gives
$L_i=\beta_i\norm{a_i}^2$ as a valid bound. If the exact bound is
zero, the component gradient is constant. Such a component still
contributes to the full gradient, and its correction is identically
zero. Giving it a positive score keeps the common sampling convention
in \eqref{eq:estimator}. Dropping an index whose difference merely
happens to vanish at one pair can lose unbiasedness at the next
iterate.

Approximate scores have a quantitative interpretation. If
$0<a\leq b$ and $aL_i\leq s_i\leq bL_i$ for every $i$, then
normalizing the $s_i$ gives
\[
 L_q=\frac{\sum_j s_j}{n}\max_i\frac{L_i}{s_i}
       \leq \frac{b}{a}\bar L .
\]
With no such comparison available, a uniform mixture
$q_i=(1-\theta)s_i/\sum_j s_j+\theta/n$, $0<\theta\leq1$,
ensures $L_q\leq L_{\max}/\theta$ for nonnegative scores with
positive sum. It supplies a check on the largest importance weight.
Equation~\eqref{eq:mismatch} determines the variance change at a
particular pair of points.

\paragraph{How much does a sampling floor cost?}
Suppose every index must have probability at least $\beta/n$, with
$0<\beta<1$. For a proposed bound $L_q\leq C$, each $q_i$ must be at
least $\max\{\beta,L_i/C\}/n$. These lower bounds can be met precisely
when their sum is at most one. The smallest feasible $C$ therefore solves
\[
 \sum_{i=1}^n\max\{\beta,L_i/C\}=n.
\]
The sum decreases continuously and strictly until all terms reach the
floor. At the solution the lower bounds already add to one, so they
give the optimal law. For example, let $(L_1,L_2,L_3)=(1,2,9)$ and
require each probability to be at least $1/6$. The optimum is
$(1/6,1/6,2/3)$, with $L_q=9/2$. Mixing the curvature law and the
uniform law in equal proportions also meets the floor. It gives
$(5/24,1/4,13/24)$ and $L_q=72/13$ because it assigns less
probability to the component with curvature nine.

\section{An epoch proof and the cost of a sampling law}
Fix $q$, an integer $m\geq1$, a step size $\eta>0$, and an initial
snapshot $w_0$. At epoch $s$, put $w=w_s$, compute the exact full
gradient $g=\nabla F(w)$, and set $x_0=w$. At inner steps
$t=0,\ldots,m-1$ draw $I_t$ independently from $q$ and perform
\begin{equation}\label{eq:inner}
 v_t=g+\frac{\nabla f_{I_t}(x_t)-\nabla f_{I_t}(w)}{nq_{I_t}},
 \qquad x_{t+1}=x_t-\eta v_t,\qquad
 w_{s+1}=\frac1m\sum_{t=0}^{m-1}x_t ,
\end{equation}
where the last assignment is made once at the end of the epoch.
The average includes $x_0$ and ends with $x_{m-1}$. A running sum
suffices. Convexity will turn a bound on the sum of the $m$ gaps
into a guarantee for the returned snapshot.

\begin{lemma}[Weighted component gradients]\label{lem:weighted}
Under Assumption~\ref{ass:geometry},
\begin{equation}\label{eq:energy}
 A_q(x):=\frac1{n^2}\sum_{i=1}^n
 \frac{\norm{\nabla f_i(x)-\nabla f_i(x_\star)}^2}{q_i}
 \leq 2L_q h(x).
\end{equation}
In particular, for fixed $x,w$, the estimator
\eqref{eq:estimator} satisfies
$\E_q\norm{v}^2\leq4L_q[h(x)+h(w)]$.
\end{lemma}
\begin{proof}
Subtract from each component its tangent at $x_\star$, writing
$B_i(x)=f_i(x)-f_i(x_\star)-
\ip{\nabla f_i(x_\star)}{x-x_\star}$. The function $B_i$ is
nonnegative, is $L_i$-smooth, and has gradient
$\nabla f_i(x)-\nabla f_i(x_\star)$. Taking a gradient step
of size $1/L_i$ in the smoothness inequality gives
$0\leq B_i(x)-\norm{\nabla B_i(x)}^2/(2L_i)$. Rearrange this as
$\norm{\nabla B_i(x)}^2\leq 2L_i B_i(x)$, divide by $n^2q_i$,
and sum over $i$ to obtain
\[
 A_q(x)\leq\frac2n\sum_i\frac{L_i}{nq_i}B_i(x)
       \leq 2L_q\,\frac1n\sum_i B_i(x)=2L_q h(x).
\]
The last equality uses $\nabla F(x_\star)=0$. For the second
claim define $a_i(y)=\nabla B_i(y)/(nq_i)$. Its $q$-mean is
$\nabla F(y)$ and its second moment is $A_q(y)$. Hence
$v=a_I(x)-[a_I(w)-\E_q a_I(w)]$. The squared norm is bounded by
twice the squared norm of each term, added together. Taking
expectations and using centering in the second term gives
$\E_q\norm{v}^2\leq2A_q(x)+2A_q(w)$, as required.
\end{proof}

\begin{theorem}[Geometric convergence of the epoch average]\label{thm:epoch}
Choose $\eta=1/(10L_q)$ and $m=\lceil50L_q/\mu\rceil$. Under
Assumption~\ref{ass:geometry}, the snapshots in \eqref{eq:inner}
satisfy $\E h(w_S)\leq2^{-S}h(w_0)$ for every integer $S\geq0$.
\end{theorem}
\begin{proof}
Condition on the starting snapshot $w$, and write $\E_t$ for
expectation given the inner history just before the draw at step $t$.
Expanding the squared distance yields
\begin{align*}
 \E_t\norm{x_{t+1}-x_\star}^2
 &=\norm{x_t-x_\star}^2-2\eta\ip{\nabla F(x_t)}{x_t-x_\star}
                                      +\eta^2\E_t\norm{v_t}^2\\
 &\leq\norm{x_t-x_\star}^2
    -2\eta(1-2L_q\eta)h(x_t)+4L_q\eta^2h(w),
\end{align*}
by unbiasedness, convexity of $F$, and Lemma~\ref{lem:weighted}.
Summing over the epoch and dropping the final nonnegative squared
distance leaves the initial distance $\norm{w-x_\star}^2$, which
strong convexity bounds by $2h(w)/\mu$. Since
$h(w_{s+1})\leq m^{-1}\sum_{t=0}^{m-1}h(x_t)$, we obtain for
$0<\eta<1/(2L_q)$
\[
 \E[h(w_{s+1})\mid w_s=w]\leq
 \left[\frac{1}{\mu\eta m(1-2L_q\eta)}
          +\frac{2L_q\eta}{1-2L_q\eta}\right]h(w).
\]
With the displayed parameters in the theorem, $1-2L_q\eta=4/5$
and each term in the brackets is at most $1/4$. The tower property
applied over successive epochs concludes the proof.
\end{proof}

\paragraph{Gradient counts and sampling overhead.}
For an objective target $0<\tau<h(w_0)$ choose
$S=\lceil\log_2(h(w_0)/\tau)\rceil$. Counting each component
gradient at each argument, an implementation that recomputes the
snapshot component gradients on demand costs at most
\begin{equation}\label{eq:work}
 N\leq S\big(n+2\lceil50L_q/\mu\rceil\big)
\end{equation}
evaluations. This includes a complete pass at the beginning of
each epoch. Storing all $n$ snapshot gradients reduces the upper
bound to $S(n+m)$ at a dense storage cost of $O(nd)$. At $x_0=w$
the first correction is zero and can be skipped in either count.
If $h(w_0)\leq\tau$, the initial snapshot meets the target.
Selecting $S$ in advance uses the initial gap or an upper bound.
The component counts assume the probabilities are already available.
For a fixed law, a cumulative distribution requires one $O(n)$
preparation and admits an $O(\log n)$ binary search per draw after
generating a uniform random number.

The $n$ in \eqref{eq:work} comes from the exact snapshot and is
independent of $q$. With uniform sampling the inner length scales
with $L_{\max}/\mu$, and with $q^L$ it scales with $\bar L/\mu$.
Even a large ratio $L_{\max}/\bar L$ has little effect on this cost
bound if the full pass already dominates the epoch. Unequal costs
can also be included explicitly. If a gradient of component $i$
costs $c_i>0$ at either point, then the expected work per epoch
for the on-demand implementation is bounded by
$\sum_i c_i+2m\sum_i q_i c_i$. In its inner-work term before
rounding $m$, the relevant product obeys
\[
 L_q\sum_i q_i c_i\geq \frac1n\sum_i L_i c_i ,
\]
by $L_q q_i\geq L_i/n$ for every $i$. The law $q^L$ attains equality.
This statement optimizes the leading product in this particular
upper bound. The variance at a single state has the different
objective \eqref{eq:variance}, and timing a real implementation
would also include the cost of choosing an index and loading its data.

\paragraph{Probabilities chosen from the past.}
The proof identifies the condition needed to vary the sampling law
within an epoch. Suppose a vector $q_t$ is chosen from the available
history before drawing $I_t$, all its entries are positive, and a
deterministic $\Lambda$ bounds $\max_i L_i/(nq_{t,i})$ at every
step. Conditional on that history, the mean and second-moment
calculations still hold when the correction uses $1/(nq_{t,I_t})$.
Replacing $L_q$ by $\Lambda$ in the step size and epoch length gives
the same contraction proof. For example, mixing any probability
vector computed from past observations with a fixed fraction
$\beta>0$ of $q^L$, where $\beta\leq1$, gives
$q_{t,i}\geq\beta q_i^L$ and permits $\Lambda=\bar L/\beta$.
Using a weight computed after observing the sampled gradient would
require a separate mean calculation. The denominator in
\eqref{eq:estimator} comes from the probability actually used to
draw that index.

\section{Recommended reading}

\paragraph{Variance-reduction methods.}
Basic guarantees \cite{ghadimi2013,gower2020,unifiedsgd2020}; gradient memories and control
variates \cite{sag2012,sdca2013,svrg2013,s2gd2013,saga2014,finito2014,proxsvrg2014}; sampling and acceleration \cite{catalyst2015,katyusha2016,svrgpp2016,katyushax2018,sagasampling2019,jacsketch2018,svrgsd2018,loopless2019,looplesssampling2021}; nonconvex and recursive
estimators \cite{reddi2016,allenzhu2016,natasha2017,sarah2017,isarah2018,scsg2017,spider2018,snvrg2018,spiderboost2019,proxsarah2020,zerosarah2021,page2021,nonconvexsampling2019}; momentum and adaptive schedules \cite{storm2019,hybrid2019,stormplus2021,superadam2021,metastorm2022,adaspider2022,jiang_adaptive2024,adasvrg2021,almosttune2020,adaptiveextra2022,alfpg2026};
second-order extensions \cite{ssrgd2019,natasha22018,svrc2019,svrcnewton2018}; lower bounds \cite{lower2023}.

\paragraph{Compositional optimization.}
Two-level  approximation \cite{scgd2014,asc2017,nasa2020,nearlyeasy2020}; finite-sum and recursive
estimators \cite{lian2017,compavg2018,civr2019,sarahcomp2019}; multilevel tracking \cite{nested2019,jiang_multilevel2022,levelindependent2020,jiang_revisiting2025};
coupled and partially observed blocks \cite{fccotheory2022,jiang_msvr2022,weakcomp2023,jiang_fcco2026,momentumcomp2025}; projection-free
methods \cite{vrfw2016,projectioncomp2022,jiang_projection2024,scgpp2019,jiang_projection2026}; statistical-model applications and federated
extensions \cite{jiang_models2023,fednest2022,jiang_models2026,localcomp2022}.

\paragraph{Sign-based optimization.}
Quantization, signSGD, majority voting, and error feedback \cite{qsgd2017,terngrad2017,signsgd2018,majority2019,errorfeedback2019};
variance-reduced sign updates and Lion \cite{jiang_sign2024,lion2023,jiang_lion2026}; compressed gradient
tracking \cite{diana2019,marina2021,jiang_distributed2026,ef212021,dasha2022}. Related distributed control-variate methods include
SCAFFOLD, FedPAGE, decentralized hybrid estimators, and ProxSkip \cite{scaffold2020,fedpage2021,hybriddecentral2021,proxskip2022}.

\paragraph{Minimax optimization.}
Finite-sum saddle-point methods, matrix games, and variance-reduced
extragradient \cite{saddle2016,matrixgames2019,svre2019,catalystminimax2020}; recursive, hybrid, adaptive, and decentralized
nonconvex minimax methods \cite{sreda2020,hybridminimax2020,adgda2023,dream2024}; a variational-inequality treatment \cite{vi2022}.



\begin{thebibliography}{100}
\small

\bibitem{svrg2013}
Rie Johnson and Tong Zhang.
\href{https://papers.nips.cc/paper_files/paper/2013/hash/ac1dd209cbcc5e5d1c6e28598e8cbbe8-Abstract.html}{Accelerating
stochastic gradient descent using predictive variance reduction}.
In \emph{NeurIPS}, volume 26, 2013.

\bibitem{proxsvrg2014}
Lin Xiao and Tong Zhang.
\href{https://arxiv.org/abs/1403.4699}{A proximal stochastic gradient
method with progressive variance reduction}.
\emph{SIAM Journal on Optimization}, 24(4):2057--2075, 2014.

\bibitem{ghadimi2013}
Saeed Ghadimi and Guanghui Lan.
\href{https://arxiv.org/abs/1309.5549}{Stochastic first- and zeroth-order
methods for nonconvex stochastic programming}.
\emph{SIAM Journal on Optimization}, 23(4):2341--2368, 2013.

\bibitem{gower2020}
Robert M. Gower, Mark Schmidt, Francis Bach, and Peter Richt\'{a}rik.
\href{https://arxiv.org/abs/2010.00892}{Variance-reduced methods for machine
learning}.
\emph{Proceedings of the IEEE}, 108(11):1968--1983, 2020.

\bibitem{unifiedsgd2020}
Eduard Gorbunov, Filip Hanzely, and Peter Richtarik.
\href{https://proceedings.mlr.press/v108/gorbunov20a.html}{A Unified Theory of SGD: Variance Reduction, Sampling, Quantization and Coordinate Descent}.
In \emph{AISTATS}, PMLR 108:680--690, 2020.

\bibitem{sag2012}
Nicolas Le Roux, Mark Schmidt, and Francis Bach.
\href{https://arxiv.org/abs/1202.6258}{A stochastic gradient method with an
exponential convergence rate for finite training sets}.
In \emph{Advances in Neural Information Processing Systems (NeurIPS)},
volume 25, 2012.

\bibitem{sdca2013}
Shai Shalev-Shwartz and Tong Zhang.
\href{https://www.jmlr.org/papers/v14/shalev-shwartz13a.html}{Stochastic Dual Coordinate Ascent Methods for Regularized Loss Minimization}.
\emph{Journal of Machine Learning Research}, 14(16):567--599, 2013.

\bibitem{s2gd2013}
Jakub Konecny and Peter Richtarik.
\href{https://arxiv.org/abs/1312.1666}{Semi-Stochastic Gradient Descent Methods}.
\emph{arXiv preprint arXiv:1312.1666}, 2013.

\bibitem{saga2014}
Aaron Defazio, Francis Bach, and Simon Lacoste-Julien.
\href{https://arxiv.org/abs/1407.0202}{SAGA: A fast incremental gradient
method with support for non-strongly convex composite objectives}.
In \emph{NeurIPS}, volume 27, 2014.

\bibitem{finito2014}
Aaron J. Defazio, Tiberio S. Caetano, and Justin Domke.
\href{https://arxiv.org/abs/1407.2710}{Finito: A Faster, Permutable Incremental Gradient Method for Big Data Problems}.
\emph{arXiv preprint arXiv:1407.2710}, 2014.

\bibitem{catalyst2015}
Hongzhou Lin, Julien Mairal, and Zaid Harchaoui.
\href{https://papers.nips.cc/paper/2015/hash/c164bbc9d6c72a52c599bbb43d8db8e1-Abstract.html}{A Universal Catalyst for First-Order Optimization}.
In \emph{NeurIPS}, volume 28, 2015.

\bibitem{katyusha2016}
Zeyuan Allen-Zhu.
\href{https://arxiv.org/abs/1603.05953}{Katyusha: The first direct
acceleration of stochastic gradient methods}.
\emph{arXiv preprint arXiv:1603.05953}, 2016.

\bibitem{svrgpp2016}
Zeyuan Allen-Zhu and Yang Yuan.
\href{https://proceedings.mlr.press/v48/allen-zhub16.html}{Improved SVRG for Non-Strongly-Convex or Sum-of-Non-Convex Objectives}.
In \emph{ICML}, PMLR 48:1080--1089, 2016.

\bibitem{katyushax2018}
Zeyuan Allen-Zhu.
\href{https://proceedings.mlr.press/v80/allen-zhu18a.html}{Katyusha X: Simple Momentum Method for Stochastic Sum-of-Nonconvex Optimization}.
In \emph{ICML}, PMLR 80:179--185, 2018.

\bibitem{sagasampling2019}
Xun Qian, Zheng Qu, and Peter Richtarik.
\href{https://proceedings.mlr.press/v97/qian19a.html}{SAGA with Arbitrary Sampling}.
In \emph{ICML}, PMLR 97:5190--5199, 2019.

\bibitem{jacsketch2018}
Robert M. Gower, Peter Richtarik, and Francis Bach.
\href{https://arxiv.org/abs/1805.02632}{Stochastic Quasi-Gradient Methods: Variance Reduction via Jacobian Sketching}.
\emph{arXiv preprint arXiv:1805.02632}, 2018.

\bibitem{svrgsd2018}
Fanhua Shang, Yuanyuan Liu, Kaiwen Zhou, James Cheng, Kelvin Kai Wing Ng, and Yuichi Yoshida.
\href{https://proceedings.mlr.press/v84/shang18a.html}{Guaranteed Sufficient Decrease for Stochastic Variance Reduced Gradient Optimization}.
In \emph{AISTATS}, PMLR 84:1027--1036, 2018.

\bibitem{loopless2019}
Dmitry Kovalev, Samuel Horvath, and Peter Richtarik.
\href{https://arxiv.org/abs/1901.08689}{Don't Jump Through Hoops and Remove Those Loops: SVRG and Katyusha are Better Without the Outer Loop}.
\emph{arXiv preprint arXiv:1901.08689}, 2019.

\bibitem{looplesssampling2021}
Xun Qian, Zheng Qu, and Peter Richtarik.
\href{https://jmlr.org/papers/v22/20-156.html}{L-SVRG and L-Katyusha with Arbitrary Sampling}.
\emph{Journal of Machine Learning Research}, 22(112), 2021.

\bibitem{reddi2016}
Sashank J. Reddi, Ahmed Hefny, Suvrit Sra, Barnabas Poczos, and Alex Smola.
\href{https://proceedings.mlr.press/v48/reddi16.html}{Stochastic variance
reduction for nonconvex optimization}.
In \emph{International Conference on Machine Learning (ICML)},
PMLR 48:314--323, 2016.

\bibitem{allenzhu2016}
Zeyuan Allen-Zhu and Elad Hazan.
\href{https://proceedings.mlr.press/v48/allen-zhua16.html}{Variance reduction
for faster non-convex optimization}.
In \emph{ICML}, PMLR 48:699--707, 2016.

\bibitem{natasha2017}
Zeyuan Allen-Zhu.
\href{https://proceedings.mlr.press/v70/allen-zhu17a.html}{Natasha: Faster Non-Convex Stochastic Optimization via Strongly Non-Convex Parameter}.
In \emph{ICML}, PMLR 70:89--97, 2017.

\bibitem{sarah2017}
Lam M. Nguyen, Jie Liu, Katya Scheinberg, and Martin Tak\'{a}\v{c}.
\href{https://arxiv.org/abs/1703.00102}{SARAH: A novel method for machine
learning problems using stochastic recursive gradient}.
In \emph{ICML}, 2017.

\bibitem{isarah2018}
Lam M. Nguyen, Katya Scheinberg, and Martin Takac.
\href{https://arxiv.org/abs/1811.10105}{Inexact SARAH Algorithm for Stochastic Optimization}.
\emph{arXiv preprint arXiv:1811.10105}, 2018.

\bibitem{scsg2017}
Lihua Lei, Cheng Ju, Jianbo Chen, and Michael I. Jordan.
\href{https://arxiv.org/abs/1706.09156}{Non-convex finite-sum optimization
via SCSG methods}.
In \emph{NeurIPS}, volume 30, 2017.

\bibitem{spider2018}
Cong Fang, Chris Junchi Li, Zhouchen Lin, and Tong Zhang.
\href{https://arxiv.org/abs/1807.01695}{SPIDER: Near-optimal non-convex
optimization via stochastic path-integrated differential estimator}.
In \emph{NeurIPS}, volume 31, 2018.

\bibitem{snvrg2018}
Dongruo Zhou, Pan Xu, and Quanquan Gu.
\href{https://arxiv.org/abs/1806.07811}{Stochastic nested variance reduction
for nonconvex optimization}.
In \emph{NeurIPS}, volume 31, 2018.

\bibitem{spiderboost2019}
Zhe Wang, Kaiyi Ji, Yi Zhou, Yingbin Liang, and Vahid Tarokh.
\href{https://arxiv.org/abs/1810.10690}{SpiderBoost and momentum: Faster
stochastic variance reduction algorithms}.
In \emph{NeurIPS}, volume 32, 2019.

\bibitem{proxsarah2020}
Nhan H. Pham, Lam M. Nguyen, Dzung T. Phan, and Quoc Tran-Dinh.
\href{https://www.jmlr.org/papers/v21/19-248.html}{ProxSARAH: An Efficient Algorithmic Framework for Stochastic Composite Nonconvex Optimization}.
\emph{Journal of Machine Learning Research}, 21(110):1--48, 2020.

\bibitem{zerosarah2021}
Zhize Li, Slavomir Hanzely, and Peter Richtarik.
\href{https://arxiv.org/abs/2103.01447}{ZeroSARAH: Efficient Nonconvex Finite-Sum Optimization with Zero Full Gradient Computation}.
\emph{arXiv preprint arXiv:2103.01447}, 2021.

\bibitem{page2021}
Zhize Li, Hongyan Bao, Xiangliang Zhang, and Peter Richt\'{a}rik.
\href{https://proceedings.mlr.press/v139/li21a.html}{PAGE: A simple and
optimal probabilistic gradient estimator for nonconvex optimization}.
In \emph{ICML}, 2021.

\bibitem{nonconvexsampling2019}
Samuel Horvath and Peter Richtarik.
\href{https://proceedings.mlr.press/v97/horvath19a.html}{Nonconvex Variance Reduced Optimization with Arbitrary Sampling}.
In \emph{ICML}, PMLR 97:2781--2789, 2019.

\bibitem{storm2019}
Ashok Cutkosky and Francesco Orabona.
\href{https://arxiv.org/abs/1905.10018}{Momentum-based variance reduction
in non-convex SGD}.
In \emph{NeurIPS}, volume 32, 2019.

\bibitem{hybrid2019}
Quoc Tran-Dinh, Nhan H. Pham, Dzung T. Phan, and Lam M. Nguyen.
\href{https://arxiv.org/abs/1907.03793}{A hybrid stochastic optimization
framework for stochastic composite nonconvex optimization}.
\emph{arXiv preprint arXiv:1907.03793}, 2019.

\bibitem{stormplus2021}
Kfir Y. Levy, Ali Kavis, and Volkan Cevher.
\href{https://proceedings.neurips.cc/paper/2021/hash/ac10ff1941c540cd87c107330996f4f6-Abstract.html}{STORM+:
Fully adaptive SGD with recursive momentum for nonconvex optimization}.
In \emph{NeurIPS}, volume 34, 2021.

\bibitem{superadam2021}
Feihu Huang, Junyi Li, and Heng Huang.
\href{https://proceedings.neurips.cc/paper/2021/hash/4be5a36cbaca8ab9d2066debfe4e65c1-Abstract.html}{SUPER-ADAM: Faster and Universal Framework of Adaptive Gradients}.
In \emph{NeurIPS}, volume 34, 2021.

\bibitem{metastorm2022}
Zijian Liu, Ta Duy Nguyen, Thien Hang Nguyen, Alina Ene, and Huy L. Nguyen.
\href{https://arxiv.org/abs/2209.14853}{META-STORM: Generalized fully-adaptive
variance reduced SGD for unbounded functions}.
\emph{arXiv preprint arXiv:2209.14853}, 2022.

\bibitem{adaspider2022}
Ali Kavis, Stratis Skoulakis, Kimon Antonakopoulos, Leello Tadesse Dadi, and Volkan Cevher.
\href{https://proceedings.neurips.cc/paper_files/paper/2022/hash/94f625dcdec313cd432d65f96fcc51c8-Abstract-Conference.html}{Adaptive Stochastic Variance Reduction for Non-convex Finite-Sum Minimization}.
In \emph{NeurIPS}, volume 35, 2022.

\bibitem{jiang_adaptive2024}
Wei Jiang, Sifan Yang, Yibo Wang, and Lijun Zhang.
\href{https://proceedings.neurips.cc/paper_files/paper/2024/hash/272efd3a6091ceefcbc79f1f3a6fdba4-Abstract-Conference.html}{Adaptive
variance reduction for stochastic optimization under weaker assumptions}.
In \emph{NeurIPS}, volume 37, pages 22047--22080, 2024.

\bibitem{adasvrg2021}
Benjamin Dubois-Taine, Sharan Vaswani, Reza Babanezhad, Mark Schmidt, and Simon Lacoste-Julien.
\href{https://arxiv.org/abs/2102.09645}{SVRG Meets AdaGrad: Painless Variance Reduction}.
\emph{arXiv preprint arXiv:2102.09645}, 2021.

\bibitem{almosttune2020}
Bingcong Li, Lingda Wang, and Georgios B. Giannakis.
\href{https://proceedings.mlr.press/v119/li20n.html}{Almost Tune-Free Variance Reduction}.
In \emph{ICML}, PMLR 119:5969--5978, 2020.

\bibitem{adaptiveextra2022}
Zijian Liu, Ta Duy Nguyen, Alina Ene, and Huy L. Nguyen.
\href{https://proceedings.mlr.press/v162/liu22o.html}{Adaptive Accelerated (Extra-)Gradient Methods with Variance Reduction}.
In \emph{ICML}, PMLR 162:13947--13994, 2022.

\bibitem{alfpg2026}
Ganzhao Yuan.
\href{https://arxiv.org/abs/2502.21099v4}{Adaptive Lipschitz-Free Proximal Gradient Methods for Stochastic Composite Nonconvex Optimization}.
\emph{arXiv preprint arXiv:2502.21099v4}, 2026.

\bibitem{ssrgd2019}
Zhize Li.
\href{https://papers.nips.cc/paper_files/paper/2019/hash/addfa9b7e234254d26e9c7f2af1005cb-Abstract.html}{SSRGD: Simple Stochastic Recursive Gradient Descent for Escaping Saddle Points}.
In \emph{NeurIPS}, volume 32, 2019.

\bibitem{natasha22018}
Zeyuan Allen-Zhu.
\href{https://proceedings.neurips.cc/paper/2018/hash/79a49b3e3762632813f9e35f4ba53d6c-Abstract.html}{Natasha 2: Faster Non-Convex Optimization Than SGD}.
In \emph{NeurIPS}, volume 31, 2018.

\bibitem{svrc2019}
Zhe Wang, Yi Zhou, Yingbin Liang, and Guanghui Lan.
\href{https://proceedings.mlr.press/v89/wang19d.html}{Stochastic Variance-Reduced Cubic Regularization for Nonconvex Optimization}.
In \emph{AISTATS}, PMLR 89:2731--2740, 2019.

\bibitem{svrcnewton2018}
Dongruo Zhou, Pan Xu, and Quanquan Gu.
\href{https://proceedings.mlr.press/v80/zhou18d.html}{Stochastic Variance-Reduced Cubic Regularized Newton Methods}.
In \emph{ICML}, PMLR 80:5990--5999, 2018.

\bibitem{lower2023}
Yossi Arjevani, Yair Carmon, John C. Duchi, Dylan J. Foster,
Nathan Srebro, and Blake Woodworth.
\href{https://doi.org/10.1007/s10107-022-01822-7}{Lower bounds for non-convex
stochastic optimization}.
\emph{Mathematical Programming}, 199:165--214, 2023.

\bibitem{scgd2014}
Mengdi Wang, Ethan X. Fang, and Han Liu.
\href{https://arxiv.org/abs/1411.3803}{Stochastic compositional gradient
descent: Algorithms for minimizing compositions of expected-value functions}.
\emph{arXiv preprint arXiv:1411.3803}, 2014.

\bibitem{asc2017}
Mengdi Wang, Ji Liu, and Ethan X. Fang.
\href{https://jmlr.org/papers/v18/16-504.html}{Accelerating stochastic
composition optimization}.
\emph{Journal of Machine Learning Research}, 18(105):1--23, 2017.

\bibitem{nasa2020}
Saeed Ghadimi, Andrzej Ruszczynski, and Mengdi Wang.
\href{https://doi.org/10.1137/18M1230542}{A Single Timescale Stochastic Approximation Method for Nested Stochastic Optimization}.
\emph{SIAM Journal on Optimization}, 2020.

\bibitem{nearlyeasy2020}
Tianyi Chen, Yuejiao Sun, and Wotao Yin.
\href{https://arxiv.org/abs/2008.10847}{Solving Stochastic Compositional Optimization is Nearly as Easy as Solving Stochastic Optimization}.
\emph{arXiv preprint arXiv:2008.10847}, 2020.

\bibitem{lian2017}
Xiangru Lian, Mengdi Wang, and Ji Liu.
\href{https://proceedings.mlr.press/v54/lian17a.html}{Finite-sum composition
optimization via variance reduced gradient descent}.
In \emph{International Conference on Artificial Intelligence and Statistics
(AISTATS)}, PMLR 54:1159--1167, 2017.

\bibitem{compavg2018}
Tsung-Yu Hsieh, Yasser El-Manzalawy, Yiwei Sun, and Vasant Honavar.
\href{https://arxiv.org/abs/1809.01225}{Compositional Stochastic Average Gradient for Machine Learning and Related Applications}.
\emph{arXiv preprint arXiv:1809.01225}, 2018.

\bibitem{civr2019}
Junyu Zhang and Lin Xiao.
\href{https://proceedings.mlr.press/v97/zhang19n.html}{A composite randomized
incremental gradient method}.
In \emph{ICML}, PMLR 97:7454--7462, 2019.

\bibitem{sarahcomp2019}
Wenqing Hu, Chris Junchi Li, Xiangru Lian, Ji Liu, and Huizhuo Yuan.
\href{https://papers.neurips.cc/paper_files/paper/2019/hash/21ce689121e39821d07d04faab328370-Abstract.html}{Efficient Smooth Non-Convex Stochastic Compositional Optimization via Stochastic Recursive Gradient Descent}.
In \emph{NeurIPS}, volume 32, 2019.

\bibitem{nested2019}
Junyu Zhang and Lin Xiao.
\href{https://arxiv.org/abs/1908.11468}{Multi-level composite stochastic
optimization via nested variance reduction}.
\emph{arXiv preprint arXiv:1908.11468}, 2019.

\bibitem{jiang_multilevel2022}
Wei Jiang, Bokun Wang, Yibo Wang, Lijun Zhang, and Tianbao Yang.
\href{https://proceedings.mlr.press/v162/jiang22c.html}{Optimal algorithms
for stochastic multi-level compositional optimization}.
In \emph{ICML}, PMLR 162:10195--10216, 2022.

\bibitem{levelindependent2020}
Krishnakumar Balasubramanian, Saeed Ghadimi, and Anthony Nguyen.
\href{https://arxiv.org/abs/2008.10526}{Stochastic Multi-level Composition Optimization Algorithms with Level-Independent Convergence Rates}.
\emph{arXiv preprint arXiv:2008.10526}, 2020.

\bibitem{jiang_revisiting2025}
Wei Jiang, Sifan Yang, Yibo Wang, Tianbao Yang, and Lijun Zhang.
\href{https://doi.org/10.1109/TPAMI.2025.3552197}{Revisiting stochastic
multi-level compositional optimization}.
\emph{IEEE Transactions on Pattern Analysis and Machine Intelligence},
47(7):5613--5624, 2025.

\bibitem{fccotheory2022}
Bokun Wang and Tianbao Yang.
\href{https://proceedings.mlr.press/v162/wang22ak.html}{Finite-Sum Coupled Compositional Stochastic Optimization: Theory and Applications}.
In \emph{ICML}, PMLR 162:23292--23317, 2022.

\bibitem{jiang_msvr2022}
Wei Jiang, Gang Li, Yibo Wang, Lijun Zhang, and Tianbao Yang.
\href{https://papers.nips.cc/paper_files/paper/2022/hash/d13ee73683fd5567e5c07634a25cd7b8-Abstract-Conference.html}{Multi-block-single-probe
variance reduced estimator for coupled compositional optimization}.
In \emph{NeurIPS}, volume 35, pages 32499--32511, 2022.

\bibitem{weakcomp2023}
Quanqi Hu, Dixian Zhu, and Tianbao Yang.
\href{https://papers.nips.cc/paper_files/paper/2023/hash/1160792eab11de2bbaf9e71fce191e8c-Abstract-Conference.html}{Non-Smooth Weakly-Convex Finite-sum Coupled Compositional Optimization}.
In \emph{NeurIPS}, volume 36, 2023.

\bibitem{jiang_fcco2026}
Wei Jiang, Sifan Yang, Yibo Wang, Lijun Zhang, and Zechao Li.
\href{https://arxiv.org/abs/2609.15723}{Solving finite-sum coupled
compositional optimization via multi-block-single-probe estimator}.
\emph{arXiv preprint arXiv:2609.15723}, 2026.

\bibitem{momentumcomp2025}
Xingyu Chen, Bokun Wang, Ming Yang, Qihang Lin, and Tianbao Yang.
\href{https://papers.nips.cc/paper_files/paper/2025/hash/714467868756e0e0614e99de02ac0032-Abstract-Conference.html}{Stochastic Momentum Methods for Non-smooth Non-Convex Finite-Sum Coupled Compositional Optimization}.
In \emph{NeurIPS}, volume 38, 2025.

\bibitem{vrfw2016}
Elad Hazan and Haipeng Luo.
\href{https://proceedings.mlr.press/v48/hazana16.html}{Variance-Reduced and Projection-Free Stochastic Optimization}.
In \emph{ICML}, PMLR 48:1263--1271, 2016.

\bibitem{projectioncomp2022}
Tesi Xiao, Krishnakumar Balasubramanian, and Saeed Ghadimi.
\href{https://proceedings.neurips.cc/paper_files/paper/2022/hash/7e16384b94a1c7e4462a70bb8fb93ca9-Abstract-Conference.html}{A Projection-free Algorithm for Constrained Stochastic Multi-level Composition Optimization}.
In \emph{NeurIPS}, volume 35, 2022.

\bibitem{jiang_projection2024}
Wei Jiang, Sifan Yang, Wenhao Yang, Yibo Wang, Yuanyu Wan, and Lijun Zhang.
\href{https://proceedings.mlr.press/v235/jiang24g.html}{Projection-free
variance reduction methods for stochastic constrained multi-level
compositional optimization}.
In \emph{ICML}, PMLR 235:21962--21987, 2024.

\bibitem{scgpp2019}
Hamed Hassani, Amin Karbasi, Aryan Mokhtari, and Zebang Shen.
\href{https://arxiv.org/abs/1902.06992}{Stochastic Conditional Gradient++}.
\emph{arXiv preprint arXiv:1902.06992}, 2019.

\bibitem{jiang_projection2026}
Wei Jiang, Sifan Yang, Wenhao Yang, Yibo Wang, Yuanyu Wan,
Zechao Li, and Lijun Zhang.
\href{https://arxiv.org/abs/2609.15679}{Projection-free multi-level
algorithms for stochastic constrained compositional optimization}.
\emph{arXiv preprint arXiv:2609.15679}, 2026.

\bibitem{jiang_models2023}
Wei Jiang, Jiayu Qin, Lingyu Wu, Changyou Chen, Tianbao Yang, and Lijun Zhang.
\href{https://proceedings.mlr.press/v202/jiang23g.html}{Learning unnormalized
statistical models via compositional optimization}.
In \emph{ICML}, PMLR 202:15105--15124, 2023.

\bibitem{fednest2022}
Davoud Ataee Tarzanagh, Mingchen Li, Christos Thrampoulidis, and Samet Oymak.
\href{https://proceedings.mlr.press/v162/tarzanagh22a.html}{FedNest: Federated Bilevel, Minimax, and Compositional Optimization}.
In \emph{ICML}, PMLR 162:21146--21179, 2022.

\bibitem{jiang_models2026}
Wei Jiang, Jiayu Qin, Lingyu Wu, Changyou Chen, Tianbao Yang, and Lijun Zhang.
\href{https://jiangw1998.github.io/pdf/TPAMI-2026-Jiang.pdf}{Optimizing
unnormalized statistical models through compositional optimization}.
\emph{IEEE Transactions on Pattern Analysis and Machine Intelligence},
48(2):1949--1960, 2026.

\bibitem{localcomp2022}
Hongchang Gao, Junyi Li, and Heng Huang.
\href{https://proceedings.mlr.press/v162/gao22c.html}{On the Convergence of Local Stochastic Compositional Gradient Descent with Momentum}.
In \emph{ICML}, PMLR 162:7017--7035, 2022.

\bibitem{qsgd2017}
Dan Alistarh, Demjan Grubic, Jerry Li, Ryota Tomioka, and Milan Vojnovic.
\href{https://papers.nips.cc/paper/2017/hash/6c340f25839e6acdc73414517203f5f0-Abstract.html}{QSGD: Communication-Efficient SGD via Gradient Quantization and Encoding}.
In \emph{NeurIPS}, volume 30, 2017.

\bibitem{terngrad2017}
Wei Wen, Cong Xu, Feng Yan, Chunpeng Wu, Yandan Wang, Yiran Chen, and Hai Li.
\href{https://arxiv.org/abs/1705.07878}{TernGrad: Ternary Gradients to Reduce Communication in Distributed Deep Learning}.
In \emph{NeurIPS}, volume 30, 2017.

\bibitem{signsgd2018}
Jeremy Bernstein, Yu-Xiang Wang, Kamyar Azizzadenesheli, and Anima Anandkumar.
\href{https://proceedings.mlr.press/v80/bernstein18a.html}{signSGD:
Compressed optimisation for non-convex problems}.
In \emph{ICML}, PMLR 80:560--569, 2018.

\bibitem{majority2019}
Jeremy Bernstein, Jiawei Zhao, Kamyar Azizzadenesheli, and Anima Anandkumar.
\href{https://arxiv.org/abs/1810.05291}{signSGD with majority vote is
communication efficient and fault tolerant}.
In \emph{International Conference on Learning Representations (ICLR)}, 2019.

\bibitem{errorfeedback2019}
Sai Praneeth Karimireddy, Quentin Rebjock, Sebastian U. Stich, and Martin Jaggi.
\href{https://proceedings.mlr.press/v97/karimireddy19a.html}{Error feedback
fixes SignSGD and other gradient compression schemes}.
In \emph{ICML}, PMLR 97:3252--3261, 2019.

\bibitem{jiang_sign2024}
Wei Jiang, Sifan Yang, Wenhao Yang, and Lijun Zhang.
\href{https://papers.nips.cc/paper_files/paper/2024/hash/3b7db05c0e383518d789b6e93131f1f0-Abstract-Conference.html}{Efficient
sign-based optimization: Accelerating convergence via variance reduction}.
In \emph{NeurIPS}, volume 37, pages 33891--33932, 2024.

\bibitem{lion2023}
Xiangning Chen, Chen Liang, Da Huang, Esteban Real, Kaiyuan Wang,
Hieu Pham, Xuanyi Dong, Thang Luong, Cho-Jui Hsieh, Yifeng Lu, and Quoc V. Le.
\href{https://proceedings.neurips.cc/paper_files/paper/2023/hash/9a39b4925e35cf447ccba8757137d84f-Abstract.html}{Symbolic
discovery of optimization algorithms}.
In \emph{NeurIPS}, volume 36, 2023.

\bibitem{jiang_lion2026}
Wei Jiang, Mao Xu, Wenhao Yang, Yibo Wang, Zechao Li, and Lijun Zhang.
\href{https://proceedings.mlr.press/v306/jiang26ax.html}{Convergence analysis
of the Lion optimizer in centralized and distributed settings}.
In \emph{ICML}, PMLR 306:53308--53333, 2026.

\bibitem{diana2019}
Konstantin Mishchenko, Eduard Gorbunov, Martin Takac, and Peter Richtarik.
\href{https://arxiv.org/abs/1901.09269}{Distributed Learning with Compressed Gradient Differences}.
\emph{arXiv preprint arXiv:1901.09269}, 2019.

\bibitem{marina2021}
Eduard Gorbunov, Konstantin P. Burlachenko, Zhize Li, and Peter Richtarik.
\href{https://proceedings.mlr.press/v139/gorbunov21a.html}{MARINA: Faster Non-Convex Distributed Learning with Compression}.
In \emph{ICML}, PMLR 139:3788--3798, 2021.

\bibitem{jiang_distributed2026}
Wei Jiang, Zechao Li, and Lijun Zhang.
\href{https://arxiv.org/abs/2609.18656}{Revisiting distributed sign-based
variance reduction}.
\emph{arXiv preprint arXiv:2609.18656}, 2026.

\bibitem{ef212021}
Peter Richtarik, Igor Sokolov, and Ilyas Fatkhullin.
\href{https://papers.nips.cc/paper_files/paper/2021/hash/231141b34c82aa95e48810a9d1b33a79-Abstract.html}{EF21: A New, Simpler, Theoretically Better, and Practically Faster Error Feedback}.
In \emph{NeurIPS}, volume 34, 2021.

\bibitem{dasha2022}
Alexander Tyurin and Peter Richtarik.
\href{https://arxiv.org/abs/2202.01268}{DASHA: Distributed Nonconvex Optimization with Communication Compression, Optimal Oracle Complexity, and No Client Synchronization}.
\emph{arXiv preprint arXiv:2202.01268}, 2022.

\bibitem{scaffold2020}
Sai Praneeth Karimireddy, Satyen Kale, Mehryar Mohri, Sashank Reddi, Sebastian Stich, and Ananda Theertha Suresh.
\href{https://proceedings.mlr.press/v119/karimireddy20a.html}{SCAFFOLD: Stochastic Controlled Averaging for Federated Learning}.
In \emph{ICML}, PMLR 119:5132--5143, 2020.

\bibitem{fedpage2021}
Haoyu Zhao, Zhize Li, and Peter Richtarik.
\href{https://arxiv.org/abs/2108.04755}{FedPAGE: A Fast Local Stochastic Gradient Method for Communication-Efficient Federated Learning}.
\emph{arXiv preprint arXiv:2108.04755}, 2021.

\bibitem{hybriddecentral2021}
Ran Xin, Usman A. Khan, and Soummya Kar.
\href{https://proceedings.mlr.press/v139/xin21a.html}{A Hybrid Variance-Reduced Method for Decentralized Stochastic Non-Convex Optimization}.
In \emph{ICML}, PMLR 139:11459--11469, 2021.

\bibitem{proxskip2022}
Konstantin Mishchenko, Grigory Malinovsky, Sebastian Stich, and Peter Richtarik.
\href{https://proceedings.mlr.press/v162/mishchenko22b.html}{ProxSkip: Yes! Local Gradient Steps Provably Lead to Communication Acceleration! Finally!}.
In \emph{ICML}, PMLR 162:15750--15769, 2022.

\bibitem{saddle2016}
P. Balamurugan and Francis Bach.
\href{https://arxiv.org/abs/1605.06398}{Stochastic variance reduction
methods for saddle-point problems}.
In \emph{NeurIPS}, volume 29, 2016.

\bibitem{matrixgames2019}
Yair Carmon, Yujia Jin, Aaron Sidford, and Kevin Tian.
\href{https://papers.nips.cc/paper_files/paper/2019/hash/6c442e0e996fa84f344a14927703a8c1-Abstract.html}{Variance Reduction for Matrix Games}.
In \emph{NeurIPS}, volume 32, 2019.

\bibitem{svre2019}
Tatjana Chavdarova, Gauthier Gidel, Francois Fleuret, and Simon Lacoste-Julien.
\href{https://papers.nips.cc/paper_files/paper/2019/hash/58a2fc6ed39fd083f55d4182bf88826d-Abstract.html}{Reducing Noise in GAN Training with Variance Reduced Extragradient}.
In \emph{NeurIPS}, volume 32, 2019.

\bibitem{catalystminimax2020}
Junchi Yang, Siqi Zhang, Negar Kiyavash, and Niao He.
\href{https://papers.nips.cc/paper_files/paper/2020/hash/3db54f5573cd617a0112d35dd1e6b1ef-Abstract.html}{A Catalyst Framework for Minimax Optimization}.
In \emph{NeurIPS}, volume 33, 2020.

\bibitem{sreda2020}
Luo Luo, Haishan Ye, Zhichao Huang, and Tong Zhang.
\href{https://papers.nips.cc/paper/2020/hash/ecb47fbb07a752413640f82a945530f8-Abstract.html}{Stochastic
recursive gradient descent ascent for stochastic nonconvex-strongly-concave
minimax problems}.
In \emph{NeurIPS}, volume 33, 2020.

\bibitem{hybridminimax2020}
Quoc Tran-Dinh, Deyi Liu, and Lam M. Nguyen.
\href{https://papers.nips.cc/paper/2020/hash/7f141cf8e7136ce8701dc6636c2a6fe4-Abstract.html}{Hybrid Variance-Reduced SGD Algorithms for Minimax Problems with Nonconvex-Linear Function}.
In \emph{NeurIPS}, volume 33, 2020.

\bibitem{adgda2023}
Feihu Huang, Xidong Wu, and Zhengmian Hu.
\href{https://proceedings.mlr.press/v206/huang23a.html}{AdaGDA: Faster
adaptive gradient descent ascent methods for minimax optimization}.
In \emph{AISTATS}, PMLR 206:2365--2389, 2023.

\bibitem{dream2024}
Lesi Chen, Haishan Ye, and Luo Luo.
\href{https://proceedings.mlr.press/v238/chen24b.html}{An Efficient Stochastic Algorithm for Decentralized Nonconvex-Strongly-Concave Minimax Optimization}.
In \emph{AISTATS}, PMLR 238:1990--1998, 2024.

\bibitem{vi2022}
Ahmet Alacaoglu and Yura Malitsky.
\href{https://proceedings.mlr.press/v178/alacaoglu22a.html}{Stochastic
variance reduction for variational inequality methods}.
In \emph{Conference on Learning Theory (COLT)}, PMLR 178:778--816, 2022.

\end{thebibliography}
\end{document}